\documentclass[11pt,reqno]{amsart}
\usepackage[T1]{fontenc}
\usepackage[utf8]{inputenc}
\usepackage{lmodern,amsmath,amssymb,mathtools,microtype}
\usepackage{xcolor,needspace}
\usepackage[colorlinks,linkcolor=blue,citecolor=blue,urlcolor=black]{hyperref}

\newif\ifshowchanges
\showchangestrue
\definecolor{revision}{RGB}{192,0,0}

\hypersetup{pdftitle={Metric theory of inhomogeneous multiplicative Diophantine approximation},
  pdfauthor={Bo Tan and Qing-Long Zhou},pdfsubject={Metric Diophantine approximation},
  pdfkeywords={inhomogeneous approximation, multiplicative approximation, coprime numerators}}

\allowdisplaybreaks[1]
\newtheorem{theorem}{Theorem}[section]
\newtheorem{lemma}[theorem]{Lemma}
\newtheorem{corollary}[theorem]{Corollary}
\newtheorem{proposition}[theorem]{Proposition}
\theoremstyle{remark}

\theoremstyle{definition}
\newtheorem*{example}{Example}
\newcommand{\N}{\mathbb N}
\newcommand{\Z}{\mathbb Z}
\newcommand{\R}{\mathbb R}
\newcommand{\T}{\mathbb T}
\newcommand{\ga}{\boldsymbol{\gamma}}
\newcommand{\xx}{\mathbf{x}}
\newcommand{\nn}{\mathbf{n}}

\makeatletter
\renewcommand{\@settitle}{%
  \topskip=16pt\relax
  \begin{center}\normalfont\bfseries
  \fontsize{12.2}{16}\selectfont\@title\par\end{center}}
\makeatother
\title[Inhomogeneous multiplicative approximation]{Metric theory of inhomogeneous\\ multiplicative Diophantine approximation}
\author[B. Tan and Q.-L. Zhou]{Bo Tan, \ \ Qing-Long Zhou$^{\ast}$}
\thanks{*Corresponding author.}
\begin{document}
\begin{abstract}
For every \(k\ge2\), we establish a complete zero--one law for inhomogeneous multiplicative
Diophantine approximation with unrestricted numerators and
arbitrary approximation functions.
This answers the unrestricted part of a question of
Fr\"uhwirth and Hauke (arXiv:2403.11257, 2024). When each numerator must be coprime
to the common denominator, convergence of a totient-weighted series
implies measure zero. Divergence on a set of denominators satisfying
either of two arithmetic conditions implies full measure.
\end{abstract}

\maketitle
\raggedbottom

\section{Introduction}

Littlewood's conjecture, formulated around 1930, asserts that for
every \(x,y\in\R\) and every \(\varepsilon>0\) there exists \(q\in\N\) such that
\[
  q\,\|qx\|\,\|qy\|<\varepsilon,
\]
where \(\|t\|=\min_{n\in\Z}|t-n|\) is the distance to the nearest integer.
Einsiedler, Katok and Lindenstrauss \cite{EKL06} proved
that the set of exceptional pairs has Hausdorff dimension zero.
The conjecture remains open even for \(x=\sqrt2\) and \(y=\sqrt3\)
\cite[\S1]{CY25}.
The corresponding metric problem asks how small the product
\(\|qx\|\,\|qy\|\) can be infinitely often for almost every pair \((x,y)\).

Let \(\T=\R/\Z\) and let \(|\cdot|\) denote normalized Lebesgue
measure on \(\T^k\). For \(k\ge1\), a shift
\(\ga=(\gamma_1,\ldots,\gamma_k)\in\R^k\) and a function
\(\psi\colon\N\to[0,1/2]\), define
\[
\begin{aligned}
 W_k^\times(\psi,\ga)
 &:=\Bigl\{\xx\in\T^k:
     \prod_{i=1}^k\|qx_i-\gamma_i\|<\psi(q)
     \quad\text{i.o. }q\in\N\Bigr\},\\[3pt]
 D_k^\times(\psi,\ga)
 &:=\Bigl\{\xx\in\T^k:
     \prod_{i=1}^k\min_{\substack{n_i\in\Z\\(n_i,q)=1}}
        |qx_i-n_i-\gamma_i|<\psi(q)
     \quad\text{i.o. }q\in\N\Bigr\}.
\end{aligned}
\]
Here \emph{i.o.} means \emph{infinitely often} and \((n,q)=\gcd(n,q)\).
The numerators are unrestricted in \(W_k^\times\) and individually
coprime to \(q\) in \(D_k^\times\). Approximation is homogeneous for
\(\ga=\mathbf0\) and inhomogeneous for \(\ga\ne\mathbf0\).
Write \(\phi\) for Euler's totient and \(\log t=\max\{1,\ln t\}\) for \(t>0\).
Terms with \(\psi(q)=0\) are taken to be zero. Our results concern \(k\ge2\).

For non-increasing \(\psi\), Gallagher's theorem \cite{Gal62} gives
\(|W_k^\times(\psi,\mathbf0)|=0\) or \(1\) according as
\(\sum_q\psi(q)\left(\log\!\frac{1}{\psi(q)}\right)^{k-1}\) converges or diverges.
For arbitrary \(\psi\), Beresnevich, Haynes and Velani \cite{BHV13}
proved zero--one laws for both homogeneous sets and obtained
full measure under an additional arithmetic hypothesis.
Their Conjectures~1 and~2 assert, respectively, that
\[
\begin{aligned}
\sum_{q\ge1}\psi(q)\left(\log\!\frac{1}{\psi(q)}\right)^{k-1}=\infty
 &\quad\Longrightarrow\quad |W_k^\times(\psi,\mathbf0)|=1,\\[3pt]
 \sum_{q\ge1}\psi(q)\Bigl(\frac{\phi(q)}q\Bigr)^k
        \left(\log\!\frac{1}{\psi(q)}\right)^{k-1}=\infty
 &\quad\Longrightarrow\quad |D_k^\times(\psi,\mathbf0)|=1.
\end{aligned}
\]
Hauke-Treuer and Ram\'irez \cite{HTR26} proved the first conjecture.
Fr\"uhwirth and Hauke \cite{FH24} proved the second in the
following stronger form$\colon$
\[
\sum_{q\ge1}\psi(q)\Bigl(\frac{\phi(q)}q\Bigr)^k
      \left(\log\!\frac q{\phi(q)\psi(q)}\right)^{k-1}=\infty
 \quad\Longleftrightarrow\quad |D_k^\times(\psi,\mathbf0)|=1.
\]

Fr\"uhwirth and Hauke \cite[\S1.5]{FH24} raised the question of whether
these criteria extend to a prescribed shift.  For unrestricted numerators,
Chow and Technau \cite[Corollary~1.11]{CT24} established the
inhomogeneous analogue of Gallagher's theorem for non-increasing \(\psi\).
For \(k\ge3\), Chow and Yu \cite[Theorem~1.17(b)]{CY25} obtained full
measure when \(\sum_{q}\psi(q)(\log q)^{k-1}=\infty\) and
\(\psi(q)\ll q^{-\varepsilon}\) for some fixed \(0<\varepsilon\le1\).
Our first theorem removes the power bound and includes \(k=2\).

\begin{theorem}\label{thm:main}
Let \(k\ge2\) and let \(\psi\colon\N\to[0,1/2]\) be arbitrary.
For every fixed \(\ga\in\R^k\),
\[
 |W_k^\times(\psi,\ga)|=
\begin{cases}
  0 &\displaystyle\text{if }\sum_{q\ge1}\psi(q)\left(\log\!\frac{1}{\psi(q)}\right)^{k-1}<\infty,\\[6pt]
  1 &\displaystyle\text{if }\sum_{q\ge1}\psi(q)\left(\log\!\frac{1}{\psi(q)}\right)^{k-1}=\infty.
 \end{cases}
\]
\end{theorem}

\smallskip\noindent\textbf{Remarks on Theorem~\ref{thm:main}.}
\begin{itemize}
\item \emph{Comparison with Chow and Yu.}
Under the bound \(\psi(q)\ll q^{-\varepsilon}\), the series
in Theorem~\ref{thm:main} and \(\sum_q\psi(q)(\log q)^{k-1}\)
converge or diverge together. This recovers
\cite[Theorem~1.17(b)]{CY25} for \(k\ge3\).
For large \(q\) with \(\psi(q)\ge q^{-2}\),
\[
 \tfrac{\varepsilon}{2}\log q\le\log(1/\psi(q))\le2\log q.
\]
Since \(t(\log(1/t))^{k-1}\) increases near zero, for large \(Q\) we have
\[
\qquad \sum_{\substack{q\ge Q\\0<\psi(q)<q^{-2}}}\!
 \psi(q)\left[(\log q)^{k-1}+\left(\log\!\frac{1}{\psi(q)}\right)^{k-1}\right]
 \ll_k\sum_{q\ge Q}\frac{(\log q)^{k-1}}{q^2}<\infty.
\]

\item \emph{The power bound.}
For non-increasing \(\psi\), one may impose the power bound by decreasing
\(\psi\) while preserving divergence \cite[Remark~1.18]{CY25}.
This reduction can fail for arbitrary \(\psi\).
For example, let \(\psi(2^j)=1/[j(\log j)^k]\) for \(j\ge3\)
and set \(\psi(q)=0\) elsewhere. Then
\[
 \sum_{q\ge1}\psi(q)\left(\log\!\frac{1}{\psi(q)}\right)^{k-1}
 \asymp_k\sum_{j\ge3}\frac1{j\log j}=\infty.
\]
Yet if \(0\le\widetilde\psi\le\psi\) and
\(\widetilde\psi(q)\ll q^{-\varepsilon}\) for some \(\varepsilon>0\), then
\[
 \sum_{q\ge1}\widetilde\psi(q)(\log q)^{k-1}
 \ll\sum_{j\ge3}2^{-\varepsilon j}j^{k-1}<\infty.
\]
\item \emph{The logarithmic factor.}
Even without a power bound, splitting at \(q^{-2}\)
shows that convergence of \(\sum_q\psi(q)(\log q)^{k-1}\)
implies \(|W_k^\times(\psi,\ga)|=0\). Divergence of this
series need not imply full measure.
For example, let \(\psi(2^j)=j^{-2}\) for \(j\ge3\)
and set \(\psi(q)=0\) elsewhere. Then, for every \(k\ge2\),
\[
\begin{aligned}
 \sum_{q\ge1}\psi(q)(\log q)^{k-1}
 &\asymp_k\sum_{j\ge3}j^{k-3}=\infty,\\
 \sum_{q\ge1}\psi(q)\left(\log\!\frac{1}{\psi(q)}\right)^{k-1}
 &\asymp_k\sum_{j\ge3}\frac{(\log j)^{k-1}}{j^2}<\infty.
\end{aligned}
\]
Thus \(\lvert W_k^\times(\psi,\ga)\rvert=0\) for every \(\ga\in\R^k\).
\item \emph{Simultaneous approximation.}
For \(k=2\), the inequality \(\max_i\|qx_i-\gamma_i\|<\sqrt{\psi(q)}\)
implies the product inequality. Hence the theorem of
Allen, Hauke-Treuer and Ram\'irez \cite[Theorem~1.1]{AHR26}
gives \(|W_2^\times(\psi,\ga)|=1\) if \(\sum_q\psi(q)=\infty\).
In the example \(\psi(2^j)=1/[j(\log j)^2]\) for \(j\ge3\) and
\(\psi(q)=0\) otherwise, the simultaneous targets have total measure at most
\(4\sum_q\psi(q)<\infty\).  Almost every point satisfies the
simultaneous inequality only finitely often but the product
inequality infinitely often.
\end{itemize}

For results on fibres obtained by fixing some coordinates of \(\xx\), see \cite{Chow18,CT24,LTZ26,Yu23}. In dimension one, Sz\"usz
\cite{Szusz} proved the inhomogeneous theorem for non-increasing
functions, and Ram\'irez \cite{Ram17} gave counterexamples without
monotonicity. For unrestricted numerators, OpenAI \cite{OpenAI26}
proved that \(\sum_q\psi(q)\phi(q)/q=\infty\) suffices for full measure.
The present authors \cite{TZ26} studied the Fourier
dimension of one-dimensional inhomogeneous approximation sets
with moving targets and coprimality restrictions.

\smallskip\noindent\textbf{Approximation along a sequence.}
Given \(a_1<a_2<\cdots\) in \(\N\) and radii \(r_n\in[0,1/2]\),
take \(\psi(a_n)=r_n\) and \(\psi(q)=0\) elsewhere. Theorem~\ref{thm:main}
then gives the zero--one law along \((a_n)\) with test series
\(\sum_n r_n(\log(1/r_n))^{k-1}\).
Fr\"uhwirth and Hauke \cite[Corollary~3]{FH24} considered the planar
homogeneous Littlewood problem along such sequences.
The homogeneous criterion follows from \cite[Theorem~1]{HTR26}.
For arbitrary shifts we obtain the following result.

\begin{corollary}\label{cor:sequence}
Let \(k\ge2\), fix \(\ga\in\R^k\), and let \(a_1<a_2<\cdots\) be positive
integers. For almost every \(\xx\in\T^k\),
\[
 \liminf_{n\to\infty} a_n\prod_{i=1}^k\|a_nx_i-\gamma_i\|
 =
 \begin{cases}
  0 &\displaystyle\text{if }\sum_{n\ge1}\frac{(\log a_n)^{k-1}}{a_n}=\infty,\\[5pt]
  +\infty &\displaystyle\text{if }\sum_{n\ge1}\frac{(\log a_n)^{k-1}}{a_n}<\infty .
 \end{cases}
\]
\end{corollary}
\begin{proof}
For \(c>0\), set \(\psi(a_n)=\min\{1/2,c/a_n\}\) and \(\psi(q)=0\)
elsewhere. For large \(n\), the inequality becomes
\(a_n\prod_i\|a_nx_i-\gamma_i\|<c\), and
\[
 \frac{c}{a_n}\left(\log\!\frac{a_n}{c}\right)^{k-1}
       \sim\frac{c(\log a_n)^{k-1}}{a_n}.
\]
Apply Theorem~\ref{thm:main} with \(c=1/m\) in the divergent case
and \(c=m\) in the convergent case. Intersecting the resulting
full-measure sets over \(m\in\N\) gives liminf zero in the first
case and \(+\infty\) in the second.
\end{proof}

Corollary~\ref{cor:sequence} also gives a density test.
Let \(A(t)=\sharp\{n:a_n\le t\}\). Tonelli's theorem and the substitution
\(t=a_n u\) in each integral give
\[
 \begin{aligned}
 \int_{1}^\infty \frac{A(t)(\log t)^{k-1}}{t^2}\,\mathrm{d}t
 &=\sum_{n\ge1}\int_{a_n}^\infty\frac{(\log t)^{k-1}}{t^2}\,\mathrm{d}t\\
 &\asymp_k\sum_{n\ge1}\frac{(\log a_n)^{k-1}}{a_n}.
 \end{aligned}
\]
Thus the liminf is 0 almost everywhere if \(A(t)\gg t/(\log t)^k\),
and $+\infty$ almost everywhere if
\(A(t)\ll t/((\log t)^k(\log\log t)^{1+\eta})\) for some \(\eta>0\).

\medskip\noindent\textbf{Coprime numerators.}
The convergence criterion of \cite{FH24} extends to every
fixed shift. For divergence we obtain two sufficient conditions.

\begin{theorem}\label{thm:coprime}
Let \(k\ge2\), let \(\psi\colon\N\to[0,1/2]\) be arbitrary, and fix \(\ga\in\R^k\).
\par\smallskip\noindent\textup{(i) Convergence.} We have
\[
 \sum_{q\ge1}\psi(q)\Bigl(\frac{\phi(q)}q\Bigr)^k
  \left(\log\!\frac q{\phi(q)\psi(q)}\right)^{k-1}<\infty
 \quad\Longrightarrow\quad |D_k^\times(\psi,\ga)|=0.
\]
\textup{(ii) Divergence.} Suppose \(\mathcal S\subseteq\N\)
satisfies at least one of the following conditions.
\begin{itemize}
\item There exists \(c>0\) such that \(\phi(q)/q\ge c\) for all
\(q\in\mathcal S\).
\item For some fixed \(0\le\theta<1-1/k\) and \(C\ge1\), all distinct
\(q,r\in\mathcal S\) satisfy \((q,r)\le C\max(q,r)^\theta\).
\end{itemize}
Then
\[
 \sum_{q\in\mathcal S}\psi(q)\Bigl(\frac{\phi(q)}q\Bigr)^k
   \left(\log\!\frac q{\phi(q)\psi(q)}\right)^{k-1}=\infty
 \quad\Longrightarrow\quad |D_k^\times(\psi,\ga)|=1.
\]
\end{theorem}

\Needspace{5\baselineskip}
\smallskip\noindent\textbf{Remarks on Theorem~\ref{thm:coprime}.}
\begin{itemize}
\item \emph{The two arithmetic conditions.}
Neither condition in part~(ii) implies the other.
If each denominator has at most \(M\) distinct prime factors,
then \(\phi(q)/q=\prod_{p\mid q}(1-1/p)\ge 2^{-M}\).
The powers of two satisfy the first condition but fail the second, since
\((q,2q)/(2q)^\theta=2^{-\theta}q^{1-\theta}\to\infty\)
for \(\theta<1\).
Conversely, as the example below shows, the second condition
may hold even when \(\phi(q)/q\to0\) along \(\mathcal S\).

\item \emph{The divergence problem.}
For \(k\ge3\), the moving-target theorem of Hauke and
Ram\'irez \cite[Theorem~1]{HR24}, applied with constant
target \(\ga\) and coordinate radius \(\tfrac12\psi(q)^{1/k}\), gives
\[
 \sum_{q\ge1}\psi(q)\Bigl(\frac{\phi(q)}q\Bigr)^k=\infty
 \quad\Longrightarrow\quad |D_k^\times(\psi,\ga)|=1.
\]
The simultaneous inequalities imply the product inequality.
For \(k\ge2\), the remaining question is whether divergence of the series
in part~(i) alone implies full measure for every fixed shift.

\item \emph{One-dimensional counterexamples.}
The examples in \cite{HMP26,HL26} do not directly resolve this
question. For certain \(\gamma\) and \(t\colon\N\to[0,1/2]\),
\[
 \sum_{q\ge1}\frac{\phi(q)}q t(q)=\infty,
 \qquad |D_1^\times(t,\gamma)|=0.
\]
Take \(\psi(q)=t(q)^k\) and \(\ga=(\gamma,\ldots,\gamma)\).
Whenever the product is less than \(t(q)^k\), at least one factor is
less than \(t(q)\). For each \(\xx\in D_k^\times(\psi,\ga)\) this happens
infinitely often in some fixed coordinate. Thus
\[
 D_k^\times(\psi,\ga)\subseteq
 \bigcup_{i=1}^k\{\xx\in\T^k:x_i\in D_1^\times(t,\gamma)\},
 \qquad |D_k^\times(\psi,\ga)|=0.
\]

The one-dimensional divergence alone does not force divergence of
\[
 \sum_{\substack{q\ge1\\t(q)>0}}
 t(q)^k\Bigl(\frac{\phi(q)}q\Bigr)^k
 \left(\log\!\frac q{\phi(q)t(q)^k}\right)^{k-1}.
\]
For \(t(p)=1/p\) on odd primes and zero elsewhere,
the one-dimensional sum diverges like \(\sum_p1/p\), whereas the
last sum converges by comparison with \(\sum_p p^{-k}(\log p)^{k-1}\).
\end{itemize}

\begin{example}
Fix \(0<\theta<1-1/k\). We construct an approximation function
\(\psi\colon\N\to[0,1/2]\) with support \(\mathcal S\) and the
following properties.
\begin{enumerate}
\setlength{\itemsep}{2pt}
\item[(i)] \(\phi(q)/q\to0\) as \(q\to\infty\) through
\(\mathcal S\).

\item[(ii)] \((q,r)\le\max(q,r)^\theta\) for all distinct
\(q,r\in\mathcal S\).

\item[(iii)] The weighted series in Theorem~\ref{thm:coprime}(i)
diverges, whereas the series obtained by omitting the
logarithmic factor converges.

\item[(iv)] For every \(0\le\theta'<\theta\) and \(C\ge1\),
the weighted series converges on any \(\mathcal S_0\subseteq\mathcal S\)
satisfying \((q,r)\le C\max(q,r)^{\theta'}\) for all distinct
\(q,r\in \mathcal S_0\).
\end{enumerate}

\smallskip
\noindent\underline{\emph{Construction.}}
For \(j\ge3\), chooose pairwise disjoint finite sets of
primes \(P_j\) with \(\sharp P_j\ge j\) and
\[
 \frac{1}{2\log j}
 \le\prod_{p\in P_j}\left(1-\frac1p\right)
 \le\frac{1}{\log j}.
\]
Start with \(j\) unused primes so large that the product exceeds
\(1/\log j\). Adjoin unused primes in increasing order until the
product is at most \(1/\log j\). This is possible since \(\sum_p1/p\)
diverges, and the last factor is at least \(1/2\).

Put \(d_j=(\prod_{p\in P_j}p)^j\).
For each of the initial \(j\) primes \(p\), let \(m_p\)
be the least positive integer such that
\(d_jp^{m_p}\ge d_j^{1/\theta}\).
Let \(\mathcal B_j\) be the set of these \(j\) denominators and put
\[
 \mathcal S=\bigcup_{j\ge3}\mathcal B_j,
 \qquad
 \psi(q)=
 \begin{cases}
 j^{-2}, & q\in\mathcal B_j,\\
 0, & q\notin\mathcal S.
 \end{cases}
\]

\smallskip
\noindent\underline{\emph{Verification.}}
Each \(q=d_jp^{m_p}\in\mathcal B_j\) has the same prime
divisors as \(d_j\), so \(\phi(q)/q=\phi(d_j)/d_j\asymp1/\log j\).
By the minimality of \(m_p\) and the bound \(p\le d_j^{1/j}\),
\[
 d_j^{1/\theta}\le q<p\,d_j^{1/\theta}
 \le d_j^{1/\theta+1/j}.
\]
Denominators in different blocks are coprime, and distinct
\(q,r\in\mathcal B_j\) satisfy
\((q,r)=d_j\le\max(q,r)^\theta\). This proves~(i) and~(ii).

For \(q\in\mathcal B_j\), we have
\[
 \psi(q)\Bigl(\frac{\phi(q)}q\Bigr)^k
 \asymp_k\frac1{j^2(\log j)^k},
 \qquad
 \log\frac{q}{\phi(q)\psi(q)}\asymp\log j.
\]
Each weighted term is therefore \(\asymp_k 1/(j^2\log j)\).
The \(j\) terms in block \(j\) contribute \(\asymp_k 1/(j\log j)\)
with the logarithmic factor and \(\asymp_k 1/(j(\log j)^k)\)
without it. Summing over \(j\) proves~(iii).

Finally, fix \(0\le\theta'<\theta\) and \(C\ge1\).
For distinct \(q,r\in\mathcal B_j\),
\[
 \frac{(q,r)}{\max(q,r)^{\theta'}}
 \ge d_j^{\,1-\theta'/\theta-\theta'/j}
 \longrightarrow\infty.
\]
Hence any \(\mathcal S_0\) as in~(iv) contains at most one denominator
from each sufficiently large block.
The corresponding subseries converges by comparison with
\(\sum_{j}1/(j^2\log j)\).

By (ii) and (iii), Theorem~\ref{thm:coprime}(ii) gives
\(|D_k^\times(\psi,\ga)|=1\) for every fixed \(\ga\).
For this example, (iv) shows that no smaller gcd exponent suffices
on any divergent subseries.
\end{example}

\Needspace{7\baselineskip}
\medskip
\noindent\textbf{Organization.}
Section~\ref{sec:mass} estimates the measures of the individual targets
and deduces convergence. Section~\ref{sec:full} reduces the divergence
proofs to equidistribution and a second-moment estimate on finite blocks.
Section~\ref{sec:grid} bounds overlaps by gcd sums, with a separate
selection of centres in dimension two for unrestricted numerators.
Under the second condition of Theorem~\ref{thm:coprime}(ii),
Section~\ref{sec:smallgcd} constructs disjoint products and controls
their intersections by counting pairs of coprime residues in each coordinate.

\section{Single-denominator estimates and convergence}\label{sec:mass}

For \(q\in\N\), define the unrestricted and coprime targets by
\[
\begin{aligned}
 A_q(\ga)&:=\Bigl\{\xx\in\T^k\colon
   \prod_{i=1}^k\|qx_i-\gamma_i\|<\psi(q)\Bigr\},\\[3pt]
 B_q(\ga)&:=\Bigl\{\xx\in\T^k\colon
   \prod_{i=1}^k\min_{\substack{n_i\in\Z\\(n_i,q)=1}}
             |qx_i-n_i-\gamma_i|<\psi(q)\Bigr\}.
\end{aligned}
\]
Then \(B_q(\ga)\subseteq A_q(\ga)\) and
\[
 W_k^\times(\psi,\ga)=\limsup_{q\to\infty}A_q(\ga),\qquad
 D_k^\times(\psi,\ga)=\limsup_{q\to\infty}B_q(\ga).
\]
For fixed \(q\), translation by \(\ga/q\) carries each homogeneous
target to its shifted counterpart. Thus neither measure depends on \(\ga\).
For the homogeneous coprime estimate, see also \cite[\S2.1]{FH24}.

\begin{lemma}\label{lem:single}
For every \(q\in\N\) and \(\ga\in\R^k\),
\begin{equation}\label{eq:exactmass}
 \begin{aligned}
 |A_q(\ga)|&\asymp_k \psi(q)\left(\log\!\frac{1}{\psi(q)}\right)^{k-1},\\
 |B_q(\ga)|&\asymp_k \psi(q)\Bigl(\frac{\phi(q)}q\Bigr)^k
                    \left(\log\!\frac q{\phi(q)\psi(q)}\right)^{k-1}.
 \end{aligned}
\end{equation}
\end{lemma}

\begin{proof}
Both targets are empty if \(\psi(q)=0\), so assume \(\psi(q)>0\).

\smallskip\noindent\emph{Unrestricted numerators.}
Under normalized Lebesgue measure on \(\T^k\), the variables
\(2\|qx_i-\gamma_i\|\), \(1\le i\le k\), are independent and
uniformly distributed on \([0,1]\). Hence
\[
 |A_q(\ga)|=P(2^k\psi(q)), \qquad P(\delta):=\left|\left\{\xx\in[0,1]^k\colon
          \prod_{i=1}^k x_i<\delta\right\}\right|.
\]
An induction on \(k\) using Fubini's theorem gives
\begin{equation}\label{eq:volume}
 P(2^kx)\asymp_k x\left(\log\!\frac1x\right)^{k-1}
 \qquad (0<x\le1/2).
\end{equation}
Taking \(x=\psi(q)\) proves the first estimate in \eqref{eq:exactmass}.

\medskip
\noindent\emph{Coprime numerators.}
Set \(X_i(x):=\frac{2\phi(q)}q\min_{(n,q)=1}|qx-n-\gamma_i|\).
To replace the factors \(X_i(x_i)\) by \(x_i\) in turn, define for \(\delta>0\) and \(0\le j\le k\)
\[
 P_j(\delta):=\left|\left\{\xx\in[0,1]^k:
 \prod_{i\le j}x_i\prod_{i>j}X_i(x_i)<\delta\right\}\right|.
\]
Thus \(P_k(\delta)=P(\delta)\) and
\(|B_q(\ga)|=P_0\!\left(2^k\psi(q)\Bigl(\frac{\phi(q)}q\Bigr)^k\right)\).

For \(\gamma\in\R\) and \(t>0\), let \(J_n=\{x\in\R:|qx-n-\gamma|<t\}\) and set
\[
 \mathcal N(x):=\sum_{\substack{n\in\Z\\(n,q)=1}}\mathbf1_{J_n}(x),
 \qquad I_q(\gamma,t):=\{x\in\T:\mathcal N(x)>0\}.
\]
Since \(J_{n+q}=J_n+1\), we have
\(\int_{\T}\mathcal N(x)\,\mathrm d x=2t\phi(q)/q=:\lambda\). We claim that
\begin{equation}\label{eq:radius}
 \frac{\lambda}{1+\lambda}\le |I_q(\gamma,t)|\le\min\{1,\lambda\}.
\end{equation}
The upper bound follows from \(\mathbf1_{I_q(\gamma,t)}\le\mathcal N\).
 By Cauchy--Schwarz,
\[\lambda^2=\left(\int_{I_{q}(\gamma,t)}\mathcal N(x)\,{\rm{d}}x\right)^{2}\le |I_q(\gamma,t)|\int_{\T}\mathcal N^2(x)\,{\rm{d}}x,\]
so the lower bound follows once we show that
\(\int_{\T}\mathcal N(x)(\mathcal N(x)-1)\,{\rm{d}}x\le\lambda^2\).

Let \(C_q(h):=\sharp\{n\bmod q:(n,q)=(n+h,q)=1\}\).
The Chinese remainder theorem gives, for every \(H>0\),
\[
 \begin{aligned}
 \sum_{1\le h\le H} C_q(h)
 &=q\sum_{1\le h\le H}\prod_{p\mid q}
   \left(1-\frac2p+\frac{\mathbf1_{p\mid h}}p\right)\\
 &\le Hq\prod_{p\mid q}\left(1-\frac2p+\frac1{p^2}\right)
 =H\frac{\phi(q)^2}{q}.
 \end{aligned}
\]

Grouping ordered pairs of distinct numerators by their distance \(h\) gives
\[
 \mathcal N(x)(\mathcal N(x)-1)
 =2\sum_{h\ge1}\sum_{\substack{n\in\Z\\(n,q)=(n+h,q)=1}}
 \mathbf1_{J_n\cap J_{n+h}}(x).
\]
Since \(|J_n\cap J_{n+h}|=\max\{2t-h,0\}/q\), integrating over one period yields
\[
 \begin{aligned}
 \int_{\T}\mathcal N(\mathcal N-1)
 &=\frac2q\sum_{1\le h<2t}(2t-h)C_q(h)\\
 &=\frac2q\int_0^{2t}\sum_{1\le h\le H}C_q(h)\,\mathrm d H
 \le\frac{2\phi(q)^2}{q^2}\int_0^{2t}H\,\mathrm d H
 =\lambda^2.
 \end{aligned}
\]
The second equality uses \(2t-h=\int_h^{2t}\mathrm d H\). This proves \eqref{eq:radius}.

Taking \(\gamma=\gamma_j\) and \(t=sq/(2\phi(q))\) in \eqref{eq:radius}
gives, for \(s>0\),
\[
 \tfrac12\min\{1,s\}\le\frac{s}{1+s}
 \le\bigl|\{x_j\in[0,1]:X_j(x_j)<s\}\bigr|\le\min\{1,s\}.
\]
Fix all coordinates except \(x_j\). If any common factor vanishes,
the sections for \(P_{j-1}(\delta)\) and \(P_j(\delta)\) are both \([0,1]\).
Otherwise they are given by \(X_j(x_j)<s\) and \(x_j<s\), respectively,
where \(s=\delta/\bigl(\prod_{i<j}x_i\prod_{i>j}X_i(x_i)\bigr)\).
The latter has length \(\min\{1,s\}\), so Fubini's theorem gives
\[
 \tfrac12 P_j(\delta)\le P_{j-1}(\delta)\le P_j(\delta)
 \qquad (1\le j\le k).
\]
Iteration yields \(2^{-k}P(\delta)\le P_0(\delta)\le P(\delta)\).
Taking \(\delta=2^k\psi(q)(\phi(q)/q)^k\) and applying \eqref{eq:volume} gives the second estimate in \eqref{eq:exactmass}, since
\[
 \log\!\frac q{\phi(q)\psi(q)}
 \le\log\!\frac{q^k}{\phi(q)^k\psi(q)}
 \le k\log\!\frac q{\phi(q)\psi(q)}.
 \qedhere
\]

\end{proof}

The convergence parts of Theorems~\ref{thm:main}
and~\ref{thm:coprime} follow immediately from
\eqref{eq:exactmass} and the first Borel--Cantelli lemma.

\section{A criterion for full measure}\label{sec:full}

In view of Lemma~\ref{lem:single}, our strategy is to select
subsets \(E_q\) of \(A_q(\ga)\) or \(B_q(\ga)\) such that
\(\sum_q|E_q|=\infty\) and satisfy the following
bounds on overlaps and local distribution.

\begin{lemma}[{\cite[Theorem~6]{BHaV24}}]\label{lem:block}
Let \(E_q\subseteq\T^k\) be measurable.
Suppose there exist finite blocks
\(\mathcal B_n\subseteq\N\) with
\(\max\mathcal B_n<\min\mathcal B_{n+1}\) such that
\begin{equation}\label{eq:block}
 \sum_{q\in\mathcal B_n}|E_q|\asymp1,
 \qquad
 \sum_{q,r\in\mathcal B_n}|E_q\cap E_r|\ll1.
\end{equation}
Suppose further that, for every axis-parallel box
\(R\subseteq\T^k\),
\begin{equation}\label{eq:local}
 \frac{|E_q\cap R|}{|E_q|}
 \longrightarrow |R|
 \qquad(q\to\infty,\ |E_q|>0).
\end{equation}
Then \(\lvert\limsup_{q\to\infty}E_q\rvert=1\).
\end{lemma}

We record two preliminary facts for the divergence proofs$\colon$
\begin{itemize}
    \item \textbf{Reduction to \(\psi(q)\to0\).}
For Theorem~\ref{thm:main}, choose successive finite blocks
\(I_j\subseteq\N\) on each of which the divergent series
has sum at least \(1\).
Set \(\widetilde\psi(q)=\psi(q)/j\) for \(q\in I_j\)
and \(\widetilde\psi(q)=0\) elsewhere.
Then \(\widetilde\psi(q)\le 1/(2j)\) on \(I_j\), so
\(\widetilde\psi(q)\to0\). Moreover,
\[
 \sum_{q\in I_j}\widetilde\psi(q)
 \left(\log\!\frac{1}{\widetilde\psi(q)}\right)^{k-1}
 \ge \frac1j\sum_{q\in I_j}\psi(q)
 \left(\log\!\frac{1}{\psi(q)}\right)^{k-1}
 \ge \frac1j.
\]
Thus the series still diverges, and
\(W_k^\times(\widetilde\psi,\ga)\subseteq W_k^\times(\psi,\ga)\).
For Theorem~\ref{thm:coprime}(ii), the same argument applies
to the weighted series with \(I_j\subseteq\mathcal S\).
We henceforth assume \(\psi(q)\to0\) and omit terms with
\(\psi(q)=0\).

\item \textbf{Counting coprime residues.}
Let \(\mu\) and \(\tau\) denote the M\"obius and divisor
functions, respectively. For any interval \(J\subseteq\T\)
and \(\gamma\in\R\), M\"obius inversion gives
\begin{equation}\label{eq:rescount}
 \begin{aligned}
 \sum_{\substack{n\bmod q\\(n,q)=1}}
 \mathbf1_J\!\left(\frac{n+\gamma}{q}\right)
 &=\sum_{e\mid q}\mu(e)
   \sum_{0\le m<q/e}
   \mathbf1_J\!\left(\frac{em+\gamma}{q}\right)\\
 &=\sum_{e\mid q}\mu(e)
   \left(\frac{q|J|}{e}+O(1)\right)
  =\phi(q)|J|+O(\tau(q)).
 \end{aligned}
\end{equation}
The inner sum counts points spaced \(e/q\) apart,
so the error is uniform in \(J\) and \(\gamma\).
Since \(q/\phi(q)\le\tau(q)\ll_\varepsilon q^\varepsilon\)
for every \(\varepsilon>0\), we obtain
\[
 \sup_{J,\gamma}\Biggl\lvert
 \frac{1}{\phi(q)}
 \sum_{\substack{n\bmod q\\(n,q)=1}}
 \mathbf1_J\!\left(\frac{n+\gamma}{q}\right)-|J|\,
 \Biggr\rvert
 \ll \frac{\tau(q)}{\phi(q)}
 \le \frac{\tau(q)^2}{q}=o(1).
\]
We shall use this estimate 
in Sections~\ref{sec:allcentres} and~\ref{sec:smallgcd} to verify \eqref{eq:local}.
\end{itemize}

\Needspace{12\baselineskip}
\section{Divergence via grid overlap estimates}\label{sec:grid}
\begingroup
\setlength{\abovedisplayskip}{4pt plus 1pt minus 1pt}
\setlength{\belowdisplayskip}{4pt plus 1pt minus 1pt}
\setlength{\abovedisplayshortskip}{2pt}
\setlength{\belowdisplayshortskip}{3pt}

We prove the divergence part of Theorem~\ref{thm:main} and
the first case of Theorem~\ref{thm:coprime}(ii), with \(q\) ranging
over \(\N\) and \(\mathcal S\), respectively.
On \(\mathcal S\), the bound \(c\le\phi(q)/q\le1\) gives
\(\log\!\frac q{\phi(q)\psi(q)}\asymp_c\log\!\frac1{\psi(q)}\),
so the two weights in \eqref{eq:exactmass} are comparable.
By Section~\ref{sec:full}, we may thus assume in both cases that
\[
 \psi(q)\to0,\qquad
 \sum_q\psi(q)\left(\log\!\frac{1}{\psi(q)}\right)^{k-1}=\infty.
\]

\subsection{Truncation and choice of centres}
For \(\nn\in\Z^k\), write \(\xx=(\nn+\ga)/q+\mathbf y\).
The product condition \(\prod_i|y_i|<\psi(q)/q^k\) allows one
coordinate to be large when another is small.
To separate the regions around distinct centres for the same \(q\),
we follow \cite{HTR26} and truncate each region to a translate of
\[
 D_q:=\left\{\mathbf y\in\R^k:
     \max_i|y_i|<\frac{\psi(q)^a}{q},\quad
     \prod_i|y_i|<\frac{\psi(q)}{q^k}\right\},
 \qquad a=\frac1{4k}.
\]

The centres \((\nn+\ga)/q\bmod 1\) with \(\nn\in(\Z/q\Z)^k\)
form a grid of \(q^k\) points. In the coprime case only the
\(\phi(q)^k\) centres with \((n_i,q)=1\) for every \(i\) are admissible.
For any nonempty set \(\mathcal C_q\) of admissible centres,
define on \(\T^k\)
\[
 E_q:=\bigcup_{\mathbf c\in\mathcal C_q}(\mathbf c+D_q)
 \ \subseteq\
 \begin{cases}
 A_q(\ga) & \text{for unrestricted numerators},\\
 B_q(\ga) & \text{for coprime numerators}.
 \end{cases}
\]

Distinct centres are at least \(1/q\) apart modulo one in some
coordinate. After discarding finitely many \(q\), each translate has width
\(2\psi(q)^a/q<1/(2q)\) in every coordinate.
The translates are therefore disjoint and
\(|E_q|=(\sharp\mathcal C_q)|D_q|\).

In each orthant, set \(u_i=q|y_i|/\psi(q)^a\).
Then \(0\le u_i<1\) and \(\prod_i u_i<\psi(q)^{1-ak}\).
Since \(1-ak=3/4\), \eqref{eq:volume} with
\(x=2^{-k}\psi(q)^{1-ak}\) yields
\begin{equation}\label{eq:mass}
 V_q:=q^k|D_q|
 =2^k\psi(q)^{ak}P\bigl(\psi(q)^{1-ak}\bigr)
 \asymp_k\psi(q)\left(\log\!\frac{1}{\psi(q)}\right)^{k-1}.
\end{equation}

As \(\sum_q V_q=\infty\) and \(V_q\le(2\psi(q)^a)^k<1\), we can
choose successive finite blocks \(\mathcal B\) with
\(1\le\sum_{q\in\mathcal B}V_q\le2\).
If \(\sharp\mathcal C_q\asymp q^k\), then
\(|E_q|=(\sharp\mathcal C_q)V_q/q^k\asymp V_q\), giving the first
bound in \eqref{eq:block}.

For any axis-parallel box \(R\subseteq\T^k\), disjointness gives
\begin{equation}\label{eq:average}
 \frac{|E_q\cap R|}{|E_q|}
 =\frac1{|E_q|}\sum_{\mathbf c\in\mathcal C_q}
   \int_{D_q}\mathbf1_R(\mathbf c+\mathbf y)\,\mathrm d\mathbf y
 =\frac1{|D_q|}\int_{D_q}
   \frac{\sharp(\mathcal C_q\cap(R-\mathbf y))}{\sharp\mathcal C_q}\,\mathrm d\mathbf y.
\end{equation}
Thus \eqref{eq:local} follows if the integrand tends to \(|R|\) uniformly in \(\mathbf y\).
\color{black}

For the second bound in \eqref{eq:block}, the diagonal contributes
\(\sum_{q\in\mathcal B}|E_q|\le\sum_{q\in\mathcal B}V_q\le2\).
It therefore suffices to prove, uniformly in \(\mathcal B\),
\[
 \sum_{\substack{q,r\in\mathcal B\\q<r}} |E_q\cap E_r|\ll1.
\]
In the rest of this section we first bound overlaps for arbitrary admissible
centres, then choose \(\mathcal C_q\) to verify \eqref{eq:block} and \eqref{eq:local}.

\subsection{The overlap of two grids}\label{sec:overlap}
Fix \(q<r\) and put \(F(\mathbf z)=|D_r\cap(D_q+\mathbf z)|\).
Lifting the disjoint translates defining \(E_q\) and \(E_r\) to \(\R^k\) gives
\[
 |E_q\cap E_r|
 =\sum_{\mathbf c\in\mathcal C_q}\sum_{\mathbf c'\in\mathcal C_r}
   \sum_{\boldsymbol\ell\in\Z^k}F(\mathbf c-\mathbf c'+\boldsymbol\ell).
\]
Let \(d=(q,r)\), \(L=qr/d\). As \(L(n/q-m/r)=(rn-qm)/d\),
the displacements lie on \(\mathcal G=(1/q-1/r)\ga+L^{-1}\Z^k\).
Since \((q/d,r/d)=1\), the map
\((n,m)\mapsto(rn-qm)/d\bmod L\) on \(\Z/q\Z\times\Z/r\Z\)
is onto with \(qr/L=d\) preimages per residue.
In \(k\) coordinates this gives at most \(d^k\) pairs for each \(\mathbf z\).
Each such pair determines \(\boldsymbol\ell=\mathbf z-\mathbf c+\mathbf c'\).

Let \(I=[-1/L,1/L)\). Each coordinate grid has two points in \(I\).
Denote by \(M_{q,r}\) the contribution from displacements in \(I^k\).

\begin{proposition}\label{prop:overlap}
For any choice of admissible centres,
\[
 \begin{aligned}
 M_{q,r}&\le 2^kd^k\min\!\left\{\frac{V_q}{q^k},\frac{V_r}{r^k}\right\},\\
 |E_q\cap E_r|-M_{q,r}
 &\ll_k V_qV_r+\frac d{\sqrt{qr}}\sqrt{V_qV_r}\,
               (\psi(q)\psi(r))^{a/2}.
 \end{aligned}
\]
\end{proposition}
\begin{proof}
Each of the \(2^k\) grid points in \(I^k\) contributes at most
\(d^k\min\{|D_q|,|D_r|\}\). It remains to bound
\(d^k\sum_{\mathbf z\in\mathcal G\setminus I^k}F(\mathbf z)\).

Fix all but the \(i\)-th coordinate and write \(f(x)=F(\mathbf z)\) for \(z_i=x\).
Along any line parallel to this axis, the nonempty sections are intervals
centred at \(0\) and \(x\). Their overlap, and hence \(f(x)\), is non-increasing
in \(|x|\). For grid values \(x\notin I\), the intervals \(J_x\) below
have disjoint interiors and satisfy \(|u|\le|x|\) for \(u\in J_x\). Thus
\[
 J_x=\begin{cases}
  [x,x+1/L],&x<-1/L,\\
  [x-1/L,x],&x\ge1/L,
 \end{cases}
 \quad
 \sum_{x\notin I} f(x)\le L\sum_{x\notin I}\int_{J_x}f(u)\,\mathrm du
 \le L\int_{\R}f(u)\,\mathrm du.
\]

Suppose exactly \(j<k\) coordinates lie in \(I\).
Fix their positions and values in one of \(2^j\binom{k}{j}\) ways.
After relabelling, write \(\mathbf z=(\mathbf v,\mathbf u)\), where
\(\mathbf v\in I^j\) is fixed and the entries of
\(\mathbf u=(u_{j+1},\ldots,u_k)\) range over grid values outside \(I\).
By monotonicity and the comparison in the last \(k-j\) coordinates,
\[
 \sum_{\mathbf u}F(\mathbf v,\mathbf u)
 \le\sum_{\mathbf u}F(\mathbf0,\mathbf u)
 \le L^{k-j}\int_{\R^{k-j}}F(\mathbf0,\mathbf u)\,\mathrm d\mathbf u.
\]
For \(j=0\), \((dL)^k\int_{\R^k}F=(qr)^k|D_q||D_r|=V_qV_r\)
by Fubini. For \(1\le j<k\) and \(\xx\in D_r\),
\(\xx-(\mathbf0,\mathbf u)\in D_q\) implies
\(|x_i-u_i|<\psi(q)^a/q\) for \(i>j\). Thus
\[
 d^kL^{k-j}\int_{\R^{k-j}}F(\mathbf0,\mathbf u)\,\mathrm d\mathbf u
 \le d^kL^{k-j}|D_r|\left(\frac{2\psi(q)^a}q\right)^{k-j}
 =2^{k-j}V_r\left(\frac dr\right)^j\psi(q)^{a(k-j)}.
\]
Translating by \(-\mathbf z\) gives \(F(\mathbf z)=|D_q\cap(D_r-\mathbf z)|\).
Changing \(\mathbf u\) to \(-\mathbf u\) thus gives the same bound with \(q,r\)
interchanged. Taking the geometric mean of the two upper bounds yields
\[
 2^{k-j}\left(\frac d{\sqrt{qr}}\right)^j\sqrt{V_qV_r}\,
       (\psi(q)\psi(r))^{a(k-j)/2}
 \ll_k\frac d{\sqrt{qr}}\sqrt{V_qV_r}\,(\psi(q)\psi(r))^{a/2},
\]
since \(d\le\sqrt{qr}\) and \(\psi\le1\). Summing over all choices for
\(1\le j<k\) and adding the case \(j=0\) proves the second bound.
\end{proof}

\subsection{Summing the overlap estimates}\label{sec:sumoverlap}
We first sum the gcd term.

\begin{lemma}\label{lem:gcd}
For each block \(\mathcal B\) chosen above and every \(\eta>0\),
\begin{equation}\label{eq:gcdblock}
 \sum_{q,r\in\mathcal B}
 \frac{(q,r)}{\sqrt{qr}}\sqrt{V_qV_r}\,
 (\psi(q)\psi(r))^\eta\ll_{k,\eta}1.
\end{equation}
\end{lemma}

\begin{proof}
Put \(c_q=\sqrt{V_q}\,\psi(q)^\eta\) and partition
\(\mathcal B\) into the dyadic levels
\[
 \mathcal B_j
 :=\{q\in\mathcal B:2^{-j-1}<\psi(q)\le2^{-j}\},
 \qquad j\ge1.
\]
For \(i,j\ge1\), write
\[
 S_{ij}:=
 \sum_{\substack{q\in\mathcal B_i\\r\in\mathcal B_j}}
 \frac{(q,r)}{\sqrt{qr}}c_qc_r.
\]
By symmetry, the sum in \eqref{eq:gcdblock} is
\[
 \sum_{j\ge1}S_{jj}
 +2\sum_{1\le i<j}S_{ij}.
\]
We estimate the two sums separately.

\smallskip
\noindent\underline{\emph{Same level.}}
For \(q\in\mathcal B_j\), \eqref{eq:mass} gives
\(V_q\gg_k2^{-j}\). Hence
\[
 2^{-j}\sharp\mathcal B_j
 \ll_k\sum_{q\in\mathcal B_j}V_q
 \le\sum_{q\in\mathcal B}V_q\le2.
\]
Applying the Dyer--Harman bound
\cite[Theorem~1]{DH86}
(see also \cite[Theorem~DH]{HTR26}), we obtain
\[
 \begin{aligned}
 S_{jj}
 \ll_\eta(\sharp\mathcal B_j)^\eta
       \sum_{q\in\mathcal B_j}c_q^2
 \ll_{k,\eta}2^{j\eta}2^{-2j\eta}
       \sum_{q\in\mathcal B_j}V_q
 \ll 2^{-j\eta}.
 \end{aligned}
\]
Consequently,
\[
 \sum_{j\ge1}S_{jj}
 \ll_{k,\eta}\sum_{j\ge1}2^{-j\eta}
 \ll_\eta1.
\]

\smallskip
\noindent\underline{\emph{Different levels.}}
Using \((q,r)=\sum_{e\mid(q,r)}\phi(e)\)
and applying Cauchy--Schwarz in \(e\), we obtain
\[
 \begin{aligned}
 S_{ij}
 =\sum_{e\ge1}\phi(e)
   \left(\sum_{\substack{q\in\mathcal B_i\\e\mid q}}
          \frac{c_q}{\sqrt q}\right)
   \left(\sum_{\substack{r\in\mathcal B_j\\e\mid r}}
          \frac{c_r}{\sqrt r}\right)
 \le\sqrt{S_{ii}S_{jj}}
 \ll_{k,\eta}2^{-(i+j)\eta/2}.
 \end{aligned}
\]
It follows that
\[
 \sum_{1\le i<j}S_{ij}
 \ll_{k,\eta}
 \left(\sum_{j\ge1}2^{-j\eta/2}\right)^2
 \ll_\eta1.
\]
Combining the two estimates proves \eqref{eq:gcdblock}.
\end{proof}

Using \((\sum_{q\in\mathcal B}V_q)^2\le4\) and \eqref{eq:gcdblock}
with \(\eta=a/2\) in Proposition~\ref{prop:overlap} gives
\begin{equation}\label{eq:marked}
 \sum_{\substack{q,r\in\mathcal B\\q<r}} |E_q\cap E_r|
 \ll_k 1+\sum_{\substack{q,r\in\mathcal B\\q<r}} M_{q,r}.
\end{equation}

\subsection{Using all admissible centres}\label{sec:allcentres}
We take all centres for unrestricted numerators with \(k\ge3\),
and all coprime centres when \(\phi(q)/q\ge c>0\).
In either case \(\sharp\mathcal C_q\asymp q^k\), so \(\sum_{q\in\mathcal B}|E_q|\asymp1\).

For fixed \(r\), group \(q<r\) by \(t=r/(q,r)\).
Then \(q=(r/t)s\) with \(1\le s<t\) and \((s,t)=1\), giving at most
\(\phi(t)\) choices. By Proposition~\ref{prop:overlap}, \(M_{q,r}\le 2^k V_r/t^k\), so
\[
 \sum_{\substack{q\in\mathcal B\\q<r}}M_{q,r}
 \le 2^k V_r\sum_{\substack{t\mid r\\t>1}}\frac{\phi(t)}{t^k}
 \le 2^k V_r\sum_{t\mid r}t^{1-k}\ll V_r.
\]
The last sum is bounded by \(\zeta(k-1)\) if \(k\ge3\), and by
\(\prod_{p\mid r}(1-1/p)^{-1}=r/\phi(r)\le1/c\) if \(k=2\).
Summing over \(r\) and using \eqref{eq:marked} gives \eqref{eq:block}.

It remains to verify \eqref{eq:local}.
In each coordinate, the proportion of centres lying in
an interval \(J\subseteq\T\) is
\[
 \begin{cases}
 |J|+O(1/q), & \text{for unrestricted numerators},\\
 |J|+O(\tau(q)/\phi(q)), & \text{for coprime numerators},
 \end{cases}
\]
by equal spacing and \eqref{eq:rescount}, respectively.
Both estimates are uniform in \(J\).
Hence, for any box \(R=J_1\times\cdots\times J_k\),
\[
 \frac{\sharp(\mathcal C_q\cap(R-\mathbf y))}
      {\sharp\mathcal C_q}
 =\prod_{i=1}^k\bigl(|J_i|+o(1)\bigr)
 =|R|+o(1)
\]
uniformly in \(\mathbf y\in\T^k\).
Substituting into \eqref{eq:average} gives
\[
 \frac{|E_q\cap R|}{|E_q|}
 =|R|+o(1),
\]
which proves \eqref{eq:local}.
Lemma~\ref{lem:block} now proves
Theorem~\ref{thm:main} for \(k\ge3\) and
Theorem~\ref{thm:coprime}(ii) under the first condition.

\subsection{Unrestricted numerators in dimension two}\label{sec:plane}
The factor \(r/\phi(r)\) in Section~\ref{sec:allcentres}
may now be unbounded. To apply \eqref{eq:gcdblock}, we follow \cite{AHR26,CT24,OpenAI26}
and select centres according to \(\ga\) so that, with \(a=1/8\) and \(b=a/100\),
\[
 M_{q,r}\ll\frac{(q,r)}{\sqrt{qr}}\sqrt{V_qV_r}\,
             (\psi(q)\psi(r))^{b/4}\qquad(q<r).
\]

\noindent\emph{Choice of centres.}
For \(\ga=\mathbf0\), requiring \(\gcd(n_1,n_2,q)=1\) prevents repetitions.
For a general shift, seek reduced fractions \(h_i/\ell_i\) satisfying
\[
 1\le\ell_i\le\psi(q)^{-2b},\qquad
 \left|\gamma_i-\frac{h_i}{\ell_i}\right|\le\psi(q)^{a/4}
 \qquad(i=1,2).
\]
For large \(q\), each fraction is unique if it exists. Indeed, \(4b<a/4\)
and \(\psi(q)\to0\) give, for distinct fractions in this range,
\[
 \left|\frac h\ell-\frac{h'}{\ell'}\right|
 \ge\frac1{\ell\ell'}\ge\psi(q)^{4b}>2\psi(q)^{a/4}.
\]
If either fraction is missing, retain all centres. Otherwise, replacing
\(\gamma_i\) by \(h_i/\ell_i\) gives \((\ell_i n_i+h_i)/(\ell_i q)\) in coordinate \(i\).
Discard \((\nn+\ga)/q\) precisely when some prime \(p\mid q\) satisfies
\begin{equation}\label{eq:discard}
 p\mid\ell_1n_1+h_1\qquad\text{and}\qquad
 p\mid\ell_2n_2+h_2.
\end{equation}

\noindent\emph{Counting the retained centres.}
Suppose first that both fractions exist. If \(p\mid\ell_i\), then
\(p\nmid h_i\), so \eqref{eq:discard} is impossible. Each prime
\(p\mid q\) with \(p\nmid\ell_1\ell_2\) excludes exactly one pair of
residues, namely \(n_i\equiv-h_i\ell_i^{-1}\pmod p\) for \(i=1,2\).
Put \(m=\prod_{p\mid q,\,p\nmid\ell_1\ell_2}p\), with the empty product
equal to \(1\). If either fraction is missing, put \(m=1\).

For \(e\mid m\), count the vectors excluded simultaneously by every
prime dividing \(e\). By the Chinese remainder theorem, the congruences
fix one residue class modulo \(e\) in each coordinate. Each class has
\(q/e\) representatives modulo \(q\), giving \((q/e)^2\) vectors in all.
Inclusion--exclusion now gives
\[
 \sharp\mathcal C_q
 =\sum_{e\mid m}\mu(e)\Bigl(\frac qe\Bigr)^2
 =q^2\prod_{p\mid m}\left(1-\frac1{p^2}\right)
 \ge q^2\prod_p\left(1-\frac1{p^2}\right)
 =\frac{q^2}{\zeta(2)}.
\]
Thus \(|E_q|=(\sharp\mathcal C_q)V_q/q^2\asymp V_q\), giving the first
bound in \eqref{eq:block}.

\smallskip\noindent\emph{Distribution in boxes.}
In each coordinate these \(q/e\) points are spaced \(e/q\) apart.
Thus \((q/e)|J_i|+O(1)\) lie in \(J_i\). For \(R=J_1\times J_2\), we obtain
\[
 \begin{aligned}
 \sharp(\mathcal C_q\cap R)
 &=\sum_{e\mid m}\mu(e)
   \prod_{i=1}^2\Bigl(\frac qe|J_i|+O(1)\Bigr)\\
 &=|R|q^2\sum_{e\mid m}\frac{\mu(e)}{e^2}
   +O\Bigl(q\sum_{e\mid m}\frac1e\Bigr)\\
 &=|R|\sharp\mathcal C_q+O(q\tau(q)).
 \end{aligned}
\]
Here the error per divisor is \(O(q/e)\) since \(q/e\ge1\), and \(m\mid q\)
gives \(\sum_{e\mid m}1/e\le\tau(q)\). Dividing by \(\sharp\mathcal C_q\asymp q^2\) gives, uniformly in \(\mathbf y\in\T^2\),
\[
 \frac{\sharp(\mathcal C_q\cap(R-\mathbf y))}{\sharp\mathcal C_q}
 =|R|+O\Bigl(\frac{\tau(q)}q\Bigr)=|R|+o(1).
\]
Averaging over \(\mathbf y\in D_q\) in \eqref{eq:average} proves \eqref{eq:local}.

\smallskip\noindent\emph{Disjointness.}
For \(q<r\), write \(q=ds,\ r=dt\) with \(d=(q,r)\).
Put \(u=\min\{\psi(q),\psi(r)\}\) and \(v=\max\{\psi(q),\psi(r)\}\). We claim that
\begin{equation}\label{eq:disjoint}
 t\le u^{-b},\quad v\le\sqrt u
 \quad\Longrightarrow\quad E_q\cap E_r=\varnothing.
\end{equation}
If the sets meet, their centres admit lifts satisfying, for \(i=1,2\),
\[
 dst\left|\frac{n_i+\gamma_i}q-\frac{m_i+\gamma_i}r\right|
 =|tn_i-sm_i+(t-s)\gamma_i|
 <t\psi(q)^a+s\psi(r)^a\le2u^{a/2-b}.
\]
The fraction \((sm_i-tn_i)/(t-s)\) has reduced denominator at most
\(t-s\le u^{-b}\le v^{-2b}\) and differs from \(\gamma_i\) by at most
\(2u^{a/2-b}\le u^{a/4}\) for large \(q\). It therefore equals \(h_i/\ell_i\)
at both denominators. Rearranging gives
\[
 t(\ell_i n_i+h_i)=s(\ell_i m_i+h_i)\qquad(i=1,2).
\]
Since \(t>s\ge1\), choose a prime \(p\mid t\).
Then \(p\mid r\) and \(p\nmid s\), so \(p\mid\ell_i m_i+h_i\) for both \(i\).
Thus \eqref{eq:discard} excludes the centre at \(r\), a contradiction.

\smallskip\noindent\emph{The remaining pairs.}
Proposition~\ref{prop:overlap} gives
\(M_{q,r}\le4d^2\min\{V_q/q^2,V_r/r^2\}\).
If \(r/d>u^{-b}\), the geometric mean bound yields
\[
 M_{q,r}\le\frac{4d^2}{qr}\sqrt{V_qV_r},\qquad
 \frac{\sqrt{qr}\,M_{q,r}}{d\sqrt{V_qV_r}}
 \le\frac{4d}{\sqrt{qr}}\le4\sqrt{\frac dr}\le4u^{b/2}.
\]
If \(r/d\le u^{-b}\) and \(M_{q,r}>0\), then \(\max\{\psi(q),\psi(r)\}>\sqrt u\)
by \eqref{eq:disjoint}. Thus \eqref{eq:mass} gives
\(\min(V_q,V_r)\ll u\log(1/u)\) and \(\max(V_q,V_r)\gg\sqrt u\).
Using \(M_{q,r}\le4\min(V_q,V_r)\) and \(\sqrt{qr}/d\le u^{-b}\) gives
\[
 \frac{\sqrt{qr}\,M_{q,r}}{d\sqrt{V_qV_r}}
 \le\frac{4r}d\sqrt{\frac{\min(V_q,V_r)}{\max(V_q,V_r)}}
 \ll u^{-b}\sqrt{\frac{u\log(1/u)}{\sqrt u}}
 \ll u^{b/2},
\]
since \(u^{1/4-b}\sqrt{\log(1/u)}\ll u^{b/2}\) for \(1/4-b>b/2\).

Since \(u^{b/2}\le(\psi(q)\psi(r))^{b/4}\), both cases give the claimed bound.
Applying \eqref{eq:gcdblock} with \(\eta=b/4\) in \eqref{eq:marked} yields
\[
 \sum_{\substack{q,r\in\mathcal B\\q<r}} |E_q\cap E_r|
 \ll 1+\sum_{\substack{q,r\in\mathcal B\\q<r}}M_{q,r}\ll1.
\]
Together with the diagonal bound, this proves \eqref{eq:block}.
Lemma~\ref{lem:block} and \(E_q\subseteq A_q(\ga)\) now give
\(|W_2^\times(\psi,\ga)|=1\), completing the proof of Theorem~\ref{thm:main}.

\endgroup

\section{Coprime divergence for denominators with small gcd}\label{sec:smallgcd}

We now treat the second case of Theorem~\ref{thm:coprime}(ii).
Suppose the weighted series diverges on \(\mathcal S\) and
\[
 (q,r)\le Cr^\theta\qquad(q<r,\ q,r\in\mathcal S),
 \qquad 0\le\theta<1-\frac1k.
\]
We construct \(E_q\subseteq B_q(\ga)\) as a disjoint union of Cartesian
products so that we can estimate intersections and verify equidistribution
one coordinate at a time. We use the gcd bound to control the error
in counting pairs of nearby centres.

By Section~\ref{sec:full} and Lemma~\ref{lem:single}, we may assume
\(\psi(q)\to0\) and \(\sum_{q\in\mathcal S}|B_q(\ga)|=\infty\).
We use the gap \(1-\theta-1/k\) to vary the radii while keeping the
counting error small. With \eqref{eq:separation} in mind, put
\[
 \delta=\frac{1-\theta-1/k}{2k+1}>0,
 \qquad 1-\theta-\frac1k-2k\delta=\delta.
\]
All implied constants in this section depend only on \(k,C,\theta\).

We first discard very small values of \(\psi\). As \(B_q(\ga)\subseteq A_q(\ga)\)
and \(x(\log(1/x))^{k-1}\) increases near zero, \eqref{eq:exactmass} gives
\[
 \sum_{\substack{q\in\mathcal S\\0<\psi(q)<q^{-1-\delta}}}|B_q(\ga)|
 \ll 1+\sum_{q\ge2}q^{-1-\delta}(\log q)^{k-1}<\infty.
\]
Thus we may restrict to \(q\in\mathcal S\) with \(\psi(q)\ge q^{-1-\delta}\)
without losing divergence. Set \(E_q=\varnothing\) for all other \(q\).

\subsection{Recovering the logarithmic factor}\label{sec:bands}
Taking all radii equal to \(\tfrac12\psi(q)^{1/k}\)
gives a product of measure \(\asymp\psi(q)(\phi(q)/q)^k\) by \eqref{eq:radius}.
To recover the logarithmic factor in \eqref{eq:exactmass}, we vary the
first \(k-1\) radii independently and keep the product of all \(k\) radii fixed.
For \(i<k\), choose integers \(j_i\) and set
\[
 1\le4^{j_i}\le\left(\frac q{\phi(q)\psi(q)}\right)^\delta,
 \qquad t_i=\tfrac12\psi(q)^{1/k}4^{j_i},
 \qquad t_k=\frac{2^{-k}\psi(q)}{t_1\cdots t_{k-1}}.
\]
Let \(E_q\) be the union, over these choices, of the products
\begin{equation}\label{eq:bands}
 \prod_{i=1}^{k-1}\bigl(I_q(\gamma_i,t_i)\setminus I_q(\gamma_i,t_i/4)\bigr)
 \ \times\ I_q(\gamma_k,t_k).
\end{equation}
Each product lies in \(B_q(\ga)\) since \(\prod_i t_i=2^{-k}\psi(q)<\psi(q)\).
Removing the inner sets makes the products disjoint. Indeed, for any two
distinct choices we may assume \(j_i'>j_i\) for some \(i<k\). Then
\[
 t_i'=4^{j_i'-j_i}t_i\ge4t_i
 \quad\Longrightarrow\quad
 I_q(\gamma_i,t_i)\subseteq I_q(\gamma_i,t_i'/4),
\]
so the two bands in coordinate \(i\) are disjoint.

We next show that each band retains at least half the measure of its
outer set. The choice of \(t_i\) gives \(t_k\le\tfrac12\psi(q)^{1/k}\) and,
uniformly for \(0<t\le\max_i t_i\),
\begin{equation}\label{eq:thin}
 \lambda=\frac{2t\phi(q)}q
 \le\psi(q)^{1/k-\delta}\Bigl(\frac{\phi(q)}q\Bigr)^{1-\delta}
 \le\psi(q)^{1/k-\delta}=o(1).
\end{equation}
Here \(\delta<1/k\) and \(\psi(q)\to0\). Once \(\lambda\le1\), \eqref{eq:radius} gives
\[
 |I_q(\gamma,t/4)|\le\frac{\lambda}{4}
 \le\frac12|I_q(\gamma,t)|,
 \qquad \frac{\lambda}{2}\le |I_q(\gamma,t)|\le\lambda .
\]
Thus each product \(P\) in \eqref{eq:bands} satisfies
\[
 |P|\asymp \prod_{i=1}^k\frac{2t_i\phi(q)}q
 =\psi(q)\Bigl(\frac{\phi(q)}q\Bigr)^k.
\]
For large \(q\), the number of admissible tuples \((j_1,\ldots,j_{k-1})\) is
\[
 \left(1+\left\lfloor\frac{\delta}{\log4}
       \log\!\frac q{\phi(q)\psi(q)}\right\rfloor\right)^{k-1}
 \asymp\left(\log\!\frac q{\phi(q)\psi(q)}\right)^{k-1}.
\]
Summing over the disjoint products and using \eqref{eq:exactmass}, we obtain
\[
 |E_q|\asymp\psi(q)\Bigl(\frac{\phi(q)}q\Bigr)^k
     \left(\log\!\frac q{\phi(q)\psi(q)}\right)^{k-1}
 \asymp|B_q(\ga)|,\qquad \sum_q|E_q|=\infty.
\]

\subsection{Pairwise intersections}
For retained denominators \(q<r\), take products \(P=\prod_iP_i\) and \(P'=\prod_iP_i'\)
from \eqref{eq:bands} at \(q\) and \(r\), respectively. We will show that
\(|P_i\cap P_i'|\ll|P_i||P_i'|\) for each \(i\). To bound the intersection
from above we enlarge each band to its outer set. By Section~\ref{sec:bands},
this at most doubles the measure of each individual factor.

\smallskip\noindent\emph{Lower bound for the radii.}
For large \(q\), \(q/\phi(q)\le\tau(q)\le q^\delta\) and
\(\psi(q)\ge q^{-1-\delta}\), so \(4^{j_i}\le q^{\delta(1+2\delta)}\le q^{2\delta}\).
It follows that
\begin{equation}\label{eq:width}
 t_i\ge t_k=\frac{\psi(q)^{1/k}}{2\cdot4^{j_1+\cdots+j_{k-1}}}
 \ge\tfrac12 q^{-(1+\delta)/k-2(k-1)\delta}
 \ge\tfrac12 q^{-1/k-2k\delta}.
\end{equation}
Fix a coordinate \(i\) and let \(w,z\) be the corresponding outer radii
at \(q,r\), respectively. The intervals in \(I_q(\gamma_i,w)\) and
\(I_r(\gamma_i,z)\) have radii \(w/q\) and \(z/r\).
Put \(d=(q,r)\) and \(\rho=w/q+z/r\). By \eqref{eq:thin},
\(w/q\le w\phi(q)/q=o(1)\), and similarly \(z/r=o(1)\).
Thus \(\rho<1/2\) for large \(q\). By \eqref{eq:width} and \(d\le Cr^\theta\),
\begin{equation}\label{eq:separation}
 \frac{\rho qr}{d}\ge\frac{rw}{d}
 \gg r^{1-\theta}q^{-1/k-2k\delta}
 \ge r^{1-\theta-1/k-2k\delta}=r^\delta.
\end{equation}
The lower bound in \eqref{eq:separation} ensures that
the error term in the following counting argument
is negligible compared with the main term.

\smallskip\noindent\emph{Counting the pairs.}
The intervals centred at \((n+\gamma_i)/q\) and \((m+\gamma_i)/r\)
can intersect only if
\[
 \left\|\frac nq-\frac mr-\gamma_i\left(\frac1r-\frac1q\right)\right\|<\rho.
\]
 We count pairs \(n\bmod q,\ m\bmod r\)
whose difference \(n/q-m/r\) lies in this arc of length \(2\rho\).

First impose \(e\mid n\) and \(f\mid m\), where \(e\mid q\) and \(f\mid r\).
Writing \(n=en'\) and \(m=fm'\) reduces the denominators to \(q/e\) and
\(r/f\). As in Section~\ref{sec:overlap}, the differences form a grid of
\(\operatorname{lcm}(q/e,r/f)\) equally spaced points, each of multiplicity
\((q/e,r/f)\le d\). Thus the number of such pairs is
\[
 (q/e,r/f)\Bigl(2\rho\operatorname{lcm}(q/e,r/f)+O(1)\Bigr)
 =2\rho\,\frac{qr}{ef}+O(d).
\]
M\"obius inversion in both variables now gives the count with
\((n,q)=(m,r)=1\) as
\[
 \begin{aligned}
 &\sum_{e\mid q}\sum_{f\mid r}\mu(e)\mu(f)
          \left(2\rho\,\frac{qr}{ef}+O(d)\right)\\
 &\quad=2\rho qr\left(\sum_{e\mid q}\frac{\mu(e)}e\right)
             \left(\sum_{f\mid r}\frac{\mu(f)}f\right)
             +O(d\tau(q)\tau(r))\\
 &\quad=2\rho\phi(q)\phi(r)+O(d\tau(q)\tau(r)).
 \end{aligned}
\]
By \eqref{eq:separation} and \(n/\phi(n)\le\tau(n)\ll_\delta n^{\delta/8}\),
the error is smaller than the main term by a power of \(r\), since
\[
 \frac{d\tau(q)\tau(r)}{\rho\phi(q)\phi(r)}
 \le\frac{d}{\rho qr}\tau(q)^2\tau(r)^2
 \ll r^{-\delta}(qr)^{\delta/4}\le r^{-\delta/2}.
\]

\noindent\emph{From counts to measures.}
Each pair contributes at most the length of the shorter interval,
\(2\min\{w/q,z/r\}\). Using \((x+y)\min\{x,y\}\le2xy\) for \(x,y>0\), we obtain
\[
 \begin{aligned}
 |I_q(\gamma_i,w)\cap I_r(\gamma_i,z)|
 &\ll \rho\phi(q)\phi(r)\min\{w/q,z/r\}\\
 &\ll\frac{w\phi(q)}q\,\frac{z\phi(r)}r.
 \end{aligned}
\]
By Section~\ref{sec:bands}, \(w\phi(q)/q\asymp|P_i|\) and
\(z\phi(r)/r\asymp|P_i'|\). Since \(P_i\) and \(P_i'\) lie in the respective
outer sets, \(|P_i\cap P_i'|\ll |P_i||P_i'|\). Multiplying gives
\[
 |P\cap P'|=\prod_i|P_i\cap P'_i|
 \ll\prod_i|P_i||P'_i|=|P||P'|.
\]
The products at each denominator are disjoint, so summing gives
\begin{equation}\label{eq:pair}
 |E_q\cap E_r|=\sum_{P,P'}|P\cap P'|
 \ll\sum_{P,P'}|P|\,|P'|=|E_q|\,|E_r|\qquad(q\ne r).
\end{equation}

\subsection{Equidistribution and full measure}
The number of products in \eqref{eq:bands} tends to infinity, so we
verify \eqref{eq:local} with an error uniform in the radii. Fix \(i\), take
\(t\) as in \eqref{eq:thin}, and let \(\mathcal N\) be the counting function
of Lemma~\ref{lem:single} with \(\gamma=\gamma_i\).

For any interval \(J\subseteq\T\), extend \(\mathbf1_J\) periodically.
Grouping the numerators modulo \(q\) and substituting
\(y=qx-n-\gamma_i\) gives
\[
 \begin{aligned}
 \int_J\mathcal N(x)\,\mathrm dx
 &=\frac1q\int_{-t}^t
   \sum_{\substack{n\bmod q\\(n,q)=1}}
   \mathbf1_J\!\left(\frac{n+\gamma_i+y}{q}\right)\,\mathrm dy\\
 &=\lambda\left(|J|+O\!\left(\frac{\tau(q)}{\phi(q)}\right)\right),
 \end{aligned}
\]
where \eqref{eq:rescount} applies uniformly in the shift \(\gamma_i+y\).

The integral counts overlaps with multiplicity. As
\(\mathcal N-\mathbf1_{I_q(\gamma_i,t)}\ge0\), the excess on \(J\)
is at most the excess on \(\T\). By \eqref{eq:radius},
\[
 \begin{aligned}
 0&\le\int_J\mathcal N(x)\,\mathrm dx-|I_q(\gamma_i,t)\cap J|\\
  &\le\lambda-|I_q(\gamma_i,t)|
  \le\lambda-\frac{\lambda}{1+\lambda}\le\lambda^2.
 \end{aligned}
\]
Now \(\tau(q)/\phi(q)=o(1)\) by Section~\ref{sec:full}, and \eqref{eq:thin}
gives \(\lambda=o(1)\) uniformly. It follows that
\[
 |I_q(\gamma_i,t)\cap J|
 =\lambda\left(|J|+O\!\left(\frac{\tau(q)}{\phi(q)}+\lambda\right)\right)
 =\lambda\bigl(|J|+o(1)\bigr).
\]
Replacing \(t\) by \(t/4\) replaces
\(\lambda\) by \(\lambda/4\). Subtracting the two estimates gives
\[
 \bigl|\bigl(I_q(\gamma_i,t)\setminus I_q(\gamma_i,t/4)\bigr)\cap J\bigr|
 =\tfrac34\lambda\bigl(|J|+o(1)\bigr).
\]
Taking \(J=\T\) in each estimate gives the corresponding total measure.
Thus for every factor \(P_i\) in \eqref{eq:bands},
\(\lvert P_i\cap J\rvert/\lvert P_i\rvert=|J|+o(1)\) uniformly in \(J\)
and in the choice of product.

For \(R=\prod_iJ_i\), disjointness gives a weighted average. Since the
weights \(|P|/|E_q|\) sum to one and the error is uniform, we have
\[
 \frac{|E_q\cap R|}{|E_q|}
 =\sum_P\frac{|P|}{|E_q|}\prod_{i=1}^k
    \frac{|P_i\cap J_i|}{|P_i|}
 =\sum_P\frac{|P|}{|E_q|}\bigl(|R|+o(1)\bigr)
 =|R|+o(1).
\]
This proves \eqref{eq:local}.

Finally, \(\sum_q|E_q|=\infty\) and \(|E_q|\le1\) allow us to choose successive
finite blocks \(\mathcal B\) with \(1\le\sum_{q\in\mathcal B}|E_q|\le2\).
Separating the diagonal and using \eqref{eq:pair}, we obtain
\[
 \begin{aligned}
 \sum_{q,r\in\mathcal B}|E_q\cap E_r|
 &=\sum_{q\in\mathcal B}|E_q|
   +2\sum_{\substack{q,r\in\mathcal B\\q<r}}|E_q\cap E_r|\\
 &\ll\sum_{q\in\mathcal B}|E_q|
   +\left(\sum_{q\in\mathcal B}|E_q|\right)^2\ll1.
 \end{aligned}
\]
This proves \eqref{eq:block}. Lemma~\ref{lem:block} gives
\(\lvert\limsup_{q\to\infty} E_q\rvert=1\). As \(E_q\subseteq B_q(\ga)\),
we conclude that \(\lvert D_k^\times(\psi,\ga)\rvert=1\), completing
the proof of Theorem~\ref{thm:coprime}.

\bigskip

\bigskip
\noindent \textbf{Acknowledgements.} This work is supported by the
National Key R\&D Program of China (No.~2024YFA1013700), the
NSFC (Nos.~12671113 and 12331005), and the Fundamental Research
Funds for the Central Universities.

\bigskip
\noindent \textbf{Statements and declarations.}
The authors declare no conflicts of interest. No datasets were generated or analysed in this study. The authors independently developed the proofs and prepared the initial draft. OpenAI tools were used to refine the English and clarify the mathematical exposition.

\end{document}